\documentclass[11pt,a4paper]{amsart}
\usepackage[T1]{fontenc}
\usepackage{lmodern,amssymb}
\usepackage{graphicx,float}
\usepackage{microtype}
\usepackage[hidelinks,pdfusetitle]{hyperref}
\hypersetup{pdftitle={Koebe Radius for Typically Real and Complex Univalent Polynomials}}
\renewcommand{\Re}{\operatorname{Re}}
\renewcommand{\Im}{\operatorname{Im}}
\newtheorem{theorem}{Theorem}
\newtheorem{lemma}{Lemma}

\title[Koebe Radius for Typically Real and Univalent Polynomials]{Koebe Radius for Typically Real and Complex Univalent Polynomials}
\author{Alexey Solyanik}
\address{Odesa Polytechnic National University, Odesa, Ukraine}
\email{solyanik@op.edu.ua}
\date{7 December 2026}
\subjclass[2020]{Primary 30C10; Secondary 30C25, 30C55}
\keywords{Koebe radius, univalent polynomials, typically real polynomials,
Brandt's polynomial, covering theorems, Chebyshev polynomials}

\begin{document}
\begin{abstract}
We consider polynomials \(p(z)=z+a_2z^2+\cdots+a_nz^n\) of degree at
most \(n\) with complex coefficients, considered in the unit disk \(|z|<1\) of the
complex plane. Such a polynomial is univalent if it is one-to-one in the
disk, and typically real if its coefficients are real and \(\Im p(z)\)
has the sign of \(\Im z\) at every nonreal point of the disk. For each of
these two classes, the Koebe radius is the radius of the largest disk
centered at the origin that lies in the image of the unit disk under
every polynomial of the class. For typically real polynomials we
prove that the Koebe radius equals \(b_n=1/(4\cos^2(\pi/(n+2)))\), and
that only Brandt's polynomial \(B_n\) and its reflection \(-B_n(-z)\)
attain it. The same value is the Koebe
radius for univalent polynomials with real coefficients. For univalent
polynomials with complex coefficients we denote the Koebe radius by
\(\rho_n\) and prove that \(\rho_n<b_n\) for every \(n\ge3\), with a
lower bound for the difference. For \(n\ge3\) the extremal polynomials
have nonreal coefficients. The radius \(\rho_3\) was found earlier by the
author. In this paper we express \(\rho_3\) in radicals
and determine \(\rho_4=0.33123\ldots\), which is already a
complicated algebraic number without a short formula.
\end{abstract}
\maketitle

Let \(f(z)\) be analytic in the unit disk \(\Delta=\{z:|z|<1\}\)
and have the expansion
\begin{equation}\label{eq:normalization}
 f(z)=z+a_2z^2+a_3z^3+\cdots .
\end{equation}
Thus \(f(0)=0\) and \(f'(0)=1\).
Throughout this paper we call such functions (or polynomials)
\emph{normalized}.

There is no disk \(B_\rho=\{z:|z|<\rho\}\) of positive radius contained
in the image of the unit disk under every normalized function.
Indeed, for each \(\varepsilon>0\) the function
\[
 f_\varepsilon(z)=\varepsilon\bigl(e^{z/\varepsilon}-1\bigr)
\]
is normalized and omits the point \(-\varepsilon\).

With a geometric restriction on the mapping, a common disk can exist.
Suppose, for example, that \(f\) is univalent, or \emph{schlicht},
so that the image of the unit disk does not overlap itself. In 1907,
while working on uniformization, Koebe proved that there is a number
\(\rho>0\) such that the image of the unit disk under every normalized
univalent function contains the disk \(B_\rho\)
\cite[p.~204]{Koebe07}. In 1909 he conjectured that the largest such
radius is \(1/4\) and that the extremal domain is a plane with a
straight slit \cite[pp.~215--216, footnote]{Koebe09}.
With the slit
on the negative real axis, the extremal function is the Koebe function
\begin{equation}\label{eq:koebe-function}
 k(z)=\frac{z}{(1-z)^2}=z+2z^2+3z^3+\cdots .
\end{equation}
It maps the unit disk onto the plane cut along the ray
\((-\infty,-1/4]\). In 1916 Bieberbach proved Koebe's conjecture
using his estimate \(|a_2|\le 2\) for the second coefficient
of normalized univalent functions \cite[pp.~945--946]{Bieberbach}.

By the \emph{Koebe radius} for a family of normalized functions we mean
the supremum of the radii \(\rho\ge0\) for which \(B_\rho\) lies in
every image \(f(\Delta)\). Bieberbach's theorem says that the Koebe
radius for all normalized univalent functions in the unit disk is
\(1/4\). The Koebe function \eqref{eq:koebe-function} is extremal
in the sense that no disk \(B_\rho\) of radius greater than \(1/4\)
is contained in \(k(\Delta)\).

We turn to normalized complex polynomials
\(p(z)=z+a_2z^2+\cdots+a_nz^n\) of degree at most \(n\).
The image of the unit disk under every such polynomial contains
the disk \(|w|<1/n\)
\cite[Lemma~3 and Corollary~2]{SolyanikCovering}. For completeness
we give the short proof. Let \(p\) have degree \(k\le n\), and suppose
that \(p\) omits \(w\) in the unit disk. Then every root
\(\zeta_j\) of \(p(z)=w\) has modulus at least one. Since \(p(0)=0\)
and \(p'(0)=1\), Viète's formulas give
\[
 \frac{1}{w}=\frac{1}{\zeta_1}+\cdots+\frac{1}{\zeta_k}.
\]
It follows that \(|1/w|\le k\le n\), so every omitted value has modulus
at least \(1/n\). The normalized polynomial
\(p(z)=\bigl((1+z)^n-1\bigr)/n\) takes the value \(-1/n\) only
at \(z=-1\). Thus the Koebe radius for all normalized complex polynomials of
degree at most \(n\), without any further restriction, is \(1/n\).

How large is the Koebe radius for univalent polynomials of degree at
most \(n\)?

In 1987 Brandt solved a related problem \cite{Brandt}.
It differs from ours in two respects. First, it concerns an interval of the real
axis rather than a disk. Second, the polynomials have real rather than
complex coefficients. For a univalent polynomial \(p\) of degree at most \(n\) with real
coefficients the image of the unit disk meets the real axis in the interval
\((p(-1),p(1))\). Brandt proved that
\(p(-1)\le-b_n\) \cite[(486)]{Brandt}, where
\begin{equation}\label{eq:brandt-distance}
 b_n=\frac{1}{4\cos^2\theta},\qquad \theta=\frac{\pi}{n+2}.
\end{equation}
Since \(-p(-z)\) belongs to the same class, also \(p(1)\ge b_n\), so
every image contains the interval \((-b_n,b_n)\). Equality holds for
his polynomial \cite[Lemma~8, (390)--(392)]{Brandt}, which can be written as
\begin{equation}\label{eq:brandt-polynomial}
 B_n(z)=\sum_{k=1}^n \frac{U'_{n+1-k}(\cos\theta)}{U'_n(\cos\theta)}\,
        U_{k-1}(\cos\theta)\,z^k ,
\end{equation}
where \(U_j(\cos t)=\sin((j+1)t)/\sin t\) are the Chebyshev polynomials
of the second kind.

\begin{figure}[t]
\centering
\includegraphics[width=\linewidth]{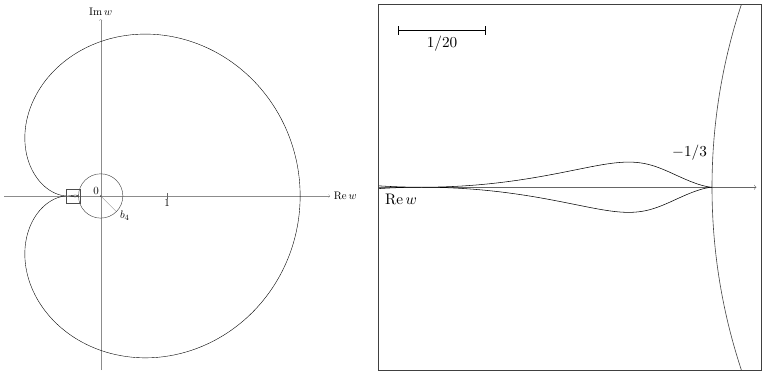}
\caption{The image \(B_4(\Delta)\) of the unit disk and a magnification of
the boxed region. The circle has radius \(b_4=1/3\).}
\label{fig:brandt-four}
\end{figure}

Brandt's argument has two steps. He first proves that \(B_n\) is
univalent \cite[Lemma~8]{Brandt}; for completeness we reproduce this
proof in Lemma~\ref{lem:brandt}. He then compares \(B_n\) only with
other univalent polynomials, using variations that stay within this
class. Strictly speaking, his result therefore concerns univalent
polynomials, and only those with real coefficients.

Dmitrishin, Smorodin and Stokolos obtained the sharp interval
$(-b_n,b_n)$ for typically real polynomials of degree at most $n$,
without assuming univalence \cite[Theorem~2]{DSScover}. Brandt's
polynomial and its reflection show sharpness at the two endpoints.
Section~\ref{sec:typically-real} contains a short proof of this fact.

The Koebe radius for normalized univalent polynomials with real
coefficients was known in low degrees. In degree two it is
\(1/2\), attained by \(z\pm z^2/2\). In 1978 Rahman and Szynal found it
in degree three \cite[Theorem~7, p.~339]{RS1978}: the radius is
\((3-\sqrt5)/2\), and the extremal polynomials are \(B_3(z)\) and \(-B_3(-z)\).
Dmitrishin, Dyakonov and Stokolos gave another proof \cite{DDSreal}.

In Section~\ref{sec:typically-real} we prove that the Koebe radius for
normalized typically real polynomials of degree at most \(n\) equals
\(b_n\). Since univalent polynomials with real coefficients are typically real,
this is also their Koebe radius. In both classes
the extremal polynomials are Brandt's polynomial and its reflection.

\begin{figure}[t]
\centering
\includegraphics[width=\linewidth]{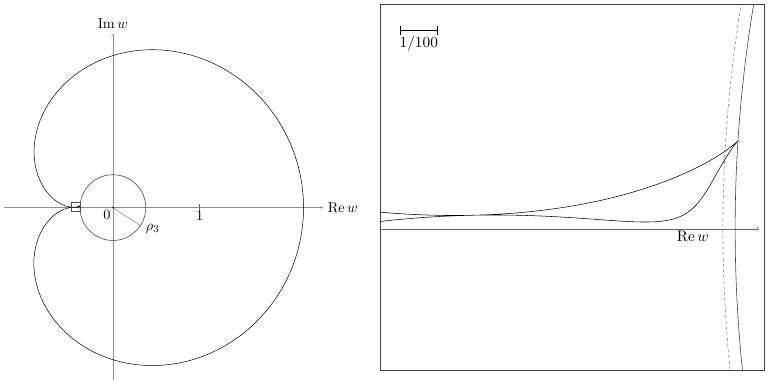}
\caption{The image of the unit disk under an extremal complex cubic and a
magnification of the boxed region. The solid circle has radius $\rho_3$,
and the dashed circle has radius $b_3$.}
\label{fig:complex-cubic-v3}
\end{figure}

Section~\ref{sec:complex-covering} turns to the Koebe radius \(\rho_n\)
for univalent polynomials with complex coefficients. For cubics the extremal polynomial was found in
\cite{Solyanik}. Here we give the radius in radicals,
\[
 \rho_3=\sqrt{\frac23-
  \frac{\sqrt[3]{2+\sqrt3}-\sqrt[3]{2-\sqrt3}}{\sqrt3}}=0.37859\ldots .
\]
It is smaller than \(b_3=(3-\sqrt5)/2=0.38196\ldots\)
(Figure~\ref{fig:complex-cubic-v3}).

\begin{figure}[t]
\centering
\includegraphics[width=\linewidth]{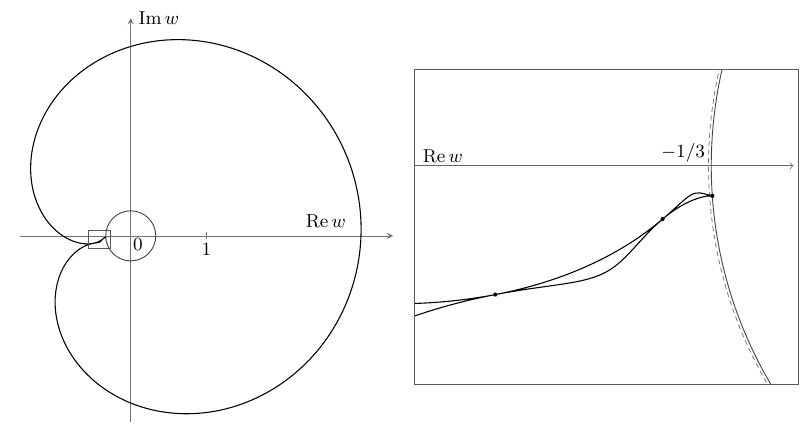}
\caption{The image of the unit disk under the extremal complex quartic.
The enlargement shows its two boundary points of self-tangency and, on
the right, the cusp on the solid circle $|w|=\rho_4$. The dashed circle
has radius $b_4=1/3$.}
\label{fig:complex-quartic-v3}
\end{figure}

Already for quartics the computation of the radius becomes a hard
algebraic problem. In Section~\ref{sec:complex-covering} we prove, with
computer assistance, that \(\rho_4=0.33123\ldots\) is the square root of
a saddle value of an explicit rational function of four real variables,
and that the extremal quartic is unique up to normalized rotations and
complex conjugation (Theorem~\ref{thm:quartic}). Its boundary curve has
a cusp at the point nearest to the origin and touches itself at two
points (Figure~\ref{fig:complex-quartic-v3}). The minimal polynomial of
\(\rho_4^2\) over \(\mathbb Q\) has degree \(74\) and Galois group
\(S_{74}\), so that \(\rho_4\) is not expressible by radicals
(Theorem~\ref{thm:quartic-galois}). In every degree the radius
\(\rho_n\) is an algebraic number. The inequality \(\rho_4<b_4=1/3\)
itself is proved in Section~\ref{sec:strict-all} without computer
assistance.

For \(n\ge4\) we compare the two radii directly.
In Section~\ref{sec:strict-all} we prove that
\[
 \rho_n\le b_n-\frac{2^{-212}}{(n+2)^{26}},\qquad n\ge4 .
\]
For \(n=4\) the proof gives an explicit univalent quartic, and for
\(n\ge5\) an explicit perturbation of Brandt's polynomial, whose image
omits a value closer to the origin than \(b_n\). For \(n=3\) the strict
inequality \(\rho_3<b_3\) follows from the exact values above.
Consequently, for \(n\ge3\) every complex univalent polynomial that is
extremal for \(\rho_n\) has nonreal coefficients.

\section{The Koebe radius for typically real polynomials}\label{sec:typically-real}

We write \(\rho_n^{\mathbb R}\) for the Koebe radius for normalized
univalent polynomials of degree at most \(n\) with real coefficients,
that is, the radius of the largest disk about the origin contained in
every image \(p(\Delta)\).

Brandt's polynomial is univalent \cite[Lemma~8]{Brandt} (see also
Lemma~\ref{lem:brandt} below). Its omitted value \(B_n(-1)=-b_n\)
therefore shows that \(\rho_n^{\mathbb R}\le b_n\). We prove that
equality holds in every degree. The proof goes through the wider class
of typically real polynomials.

Let $p(z)=z+a_2z^2+\cdots+a_nz^n$ have real coefficients.
We call $p$ \emph{typically real} in $\Delta$ if $\Im p(z)$ has
the sign of $\Im z$ at every nonreal
point of $\Delta$.

Throughout the paper \(m=n+2\) and \(a=\cos(2\pi/m)\), so that
\(b_n=1/[2(1+a)]\). Brandt's polynomial is typically real. Indeed, its
boundary values are \cite[Theorem~3.1, (3.3)]{DDSS}
\begin{equation}\label{eq:brandt-boundary}
 B_n(e^{it})=\frac{1}{2(\cos t-a)}
 +\frac{1-a}{m(\cos t-a)^2}\cot\frac t2\,\sin\frac{mt}{2}\,e^{imt/2},
 \qquad 0<t<\pi .
\end{equation}
The singularity at \(t=2\pi/m\) is removable. In particular
\(B_n(-1)=-b_n\), and \(\Im B_n(e^{it})\ge0\) on the
upper semicircle. Since \(B_n\) is real on the real diameter, the
maximum principle gives \(\Im B_n>0\) in the upper half-disk.

\begin{theorem}\label{thm:vthree-typically-real}
The Koebe radius for normalized typically real polynomials of degree at
most $n$ is $b_n$. It is attained only by Brandt's polynomial $B_n(z)$
and its reflection $-B_n(-z)$.
\end{theorem}

\begin{proof}
We first determine when a real endpoint of the image can be as close
to the origin as $b_n$. We then find a contour surrounding the origin
on which $|p|>b_n$ except possibly at $\pm1$. On its nonreal arcs a
quadrature formula places $p(z)$ in a half-plane at distance $b_n$
from zero.

For $-1<x<1$, typical reality gives
$p'(x)=\lim_{\varepsilon\downarrow0}\Im p(x+i\varepsilon)/\varepsilon\ge0$.
Since $p'(0)=1$, the
polynomial is strictly increasing on $(-1,1)$. Its real values in
$\Delta$ therefore form the interval $(p(-1),p(1))$. In particular,
$p$ omits the ray $(-\infty,p(-1)]$.

Set $a_1=1$ and let $d\sigma(x)=(2/\pi)\sqrt{1-x^2}\,dx$ on $[-1,1]$.
The polynomial $T(x)=\sum_{j=1}^n a_j U_{j-1}(x)$ is nonnegative there,
since $T(\cos t)\sin t=\Im p(e^{it})$. Orthogonality of the $U_j$ and
their generating function give
\begin{equation}\label{tr:eq:rep}
 \int T\,d\sigma=1,\qquad
 p(z)=\int_{-1}^1\frac{z\,T(x)}{1-2xz+z^2}\,d\sigma(x).
\end{equation}

Let $y_j=\cos(2\pi j/m)$, so that $y_1=a$. The endpoint estimate
follows from the identity
\[
 (1+a)[-p(-1)]-\tfrac12
 =\frac1m\sum_{j=0}^{m-1}(1-y_j)(a-y_j)T(y_j)\ge0 .
\]
Indeed, $(1-\cos t)(a-\cos t)T(\cos t)$ has degree at most $m-1$
as a trigonometric polynomial, so its mean over the $m$th roots of
unity equals its mean over the circle. Write $x=\cos t$ and denote
the latter mean by angle brackets. The finite expansion
$U_{k-1}(\cos t)=\sum_{j=0}^{k-1}e^{i(k-1-2j)t}$ gives
$\langle(1-x)U_{k-1}(x)\rangle=(-1)^{k-1}$. Thus
$\langle(1-x)T(x)\rangle=-p(-1)$, while
$\langle(1-x^2)T(x)\rangle=\tfrac12\int T\,d\sigma=\tfrac12$.
Subtracting the second mean from $1+a$ times the first gives the
identity. The term $j=0$ vanishes and $y_j\le a$ for $1\le j<m$.

In the case of equality $T$ vanishes at the distinct nodes $y_j$ with
$2\le j\le\lfloor m/2\rfloor$. Each interior zero has multiplicity
at least two because $T\ge0$. The last node is $-1$ when $m$ is even.
Counting it once in that case gives at least $n-1$ zeros with
multiplicity. Since $\deg T\le n-1$, the normalization
$\int T\,d\sigma=1$ determines $T$ uniquely, and
\eqref{tr:eq:rep} determines $p$. Brandt's polynomial attains
equality. Applying this to $-p(-z)$ gives $p(1)\ge b_n$ with equality only at
$-B_n(-z)$. The real interval $(p(-1),p(1))$ shows that these two
polynomials omit $-b_n$ and $b_n$, respectively.

For $n=1$ the only polynomial is $p(z)=z$. For $n=2$ write
$p(z)=z+\alpha z^2$. By continuity,
$\Im p(e^{it})=\sin t(1+2\alpha\cos t)\ge0$
for $0<t<\pi$, so $|\alpha|\le1/2$. On the unit circle
$|p(z)|\ge1-|\alpha|\ge1/2=b_2$. Rouché's theorem gives the disk
inclusion, and equality is possible only for $\alpha=\pm1/2$, the two
extremal polynomials above.

Suppose now that $n\ge3$.
Fix $0<|z|<1$, put $s=\Re z$, $R=|z|^2$, $\xi=(z+z^{-1})/2$, and write
\[
 d\nu(x)=\frac{d\sigma(x)}{|1-2xz+z^2|^2}.
\]
Let $k=\lceil n/2\rceil$. Consider the real symmetric tridiagonal matrix
$J$ of order $k+1$. Its first diagonal entry is $s$, its last is $\omega$,
and all intervening entries are zero. The first off-diagonal entry is
$\sqrt{1-R}/2$ and all subsequent off-diagonal entries are $1/2$.
For even $n$ take $\omega=0$. For odd $n$ we may choose $\omega$.

The eigenvalues $x_j$ of $J$ are the nodes of a quadrature formula
for $\nu$ that is exact through degree $n+1$.
Put $q(\zeta)=1-2s\zeta+R\zeta^2=(1-z\zeta)(1-\bar z\zeta)$ and
$P_j=U_j-2sU_{j-1}+RU_{j-2}$, with $U_{-1}=0$, $U_{-2}=-1$.
For $x=\cos\varphi$ one has $|q(e^{i\varphi})|=|1-2xz+z^2|$ and
\[
 \frac{P_j(\cos\varphi)\sin\varphi}{|q(e^{i\varphi})|^2}
 =\Im\frac{e^{i(j+1)\varphi}}{q(e^{i\varphi})}.
\]
The sine series on the right begins at frequency $j+1$ with coefficient
one. Thus $\int P_j U_i\,d\nu=0$ for $i<j$ and equals one for $i=j$.
In particular $\int d\nu=1/(1-R)$. An orthonormal basis for the
polynomials is $\sqrt{1-R},P_1,P_2,\ldots$. By the Chebyshev recurrence,
multiplication by $x$ in this basis has precisely the entries just
specified, with zero diagonal after the first entry.

Let $\mathbf e_0$ denote the first coordinate vector. A term of the moment
$(J^\ell \mathbf e_0,\mathbf e_0)$ corresponds to a walk of length $\ell$
which returns to its starting point. Using the last diagonal entry
requires at least $2k+1$ steps. To reach the first omitted coordinate and
return requires at least $2k+2$. Thus the finite matrix gives the moments
of $\nu/\int d\nu$ through degree $2k+1$ if $\omega=0$, and through degree
$2k$ for every $\omega$. This gives the stated exactness, with nonnegative
weights by the spectral theorem.

Put $d=1/(4b_n)=(1+a)/2$. For a real $c$ with $|\xi-c|=d$, write
$W=(\xi-c)/d$ and $h(x)=d^2-(x-c)^2$. Since
$1-2xz+z^2=2z(\xi-x)$, taking real parts in \eqref{tr:eq:rep} gives
\[
 \Re\bigl(Wp(z)\bigr)-b_n=\frac{R}{d}\int_{-1}^1 h(x)T(x)\,d\nu(x).
\]
If the nodes lie in $(c-d,c+d)\subset[-1,1]$, then $h(x_j)>0$ and
$T(x_j)\ge0$. The quadrature is exact for both $T$ and $hT$, and
$\int T\,d\nu>0$, so $\int hT\,d\nu>0$. Hence $|p(z)|>b_n$.
With $\kappa=1-d$, the interval centered at $c=\kappa s$ and of
half-length $d$ reaches $1$ at $z=1$ and $-1$ at $z=-1$. We take
as our contour $\Gamma$ the curve
\begin{equation}\label{tr:eq:contour}
 |\xi-\kappa s|=d,\qquad \xi=\tfrac12(z+z^{-1}),\quad s=\Re z.
\end{equation}
Writing $z=re^{i\varphi}$, its equation becomes
\[
 (r^{-1}+ar)^2\cos^2\varphi+(r^{-1}-r)^2\sin^2\varphi=4d^2.
\]
The left side decreases strictly on $0<r\le1$, from infinity to
$4d^2\cos^2\varphi$. Hence the contour is a simple closed polar curve,
with $r=1$ precisely at $z=\pm1$. At every other point $-1<s<1$ and
$R<1$. Substitution in \eqref{tr:eq:contour} gives
\begin{equation}\label{tr:eq:identity}
 s^2=\frac{(1+a)^2R-(1-R)^2}{(1+a)(2-(1-a)R)},\qquad
 \frac{1-R}{1-s^2}=\frac{(1+a)(2-(1-a)R)}{3+2a-R}.
\end{equation}

First suppose $n\ge4$. At a nonreal point of the contour we choose $\omega$
so that every eigenvalue of $J$ lies strictly between $\kappa s-d$ and $\kappa s+d$.
Then $a\ge1/2$, and \eqref{tr:eq:identity} gives
$(1-R)/(1-s^2)\le d$, since $(1-2a)(1-R)\le0$. Write $\eta=0$ for
even $n$ and $\eta=1$ for odd $n$, and take $\omega=\eta s/2$. Let $G$ be
the $k$-by-$k$ matrix with zero diagonal and off-diagonal entries $1/2$,
and let $\mathbf e_1,\mathbf e_k$ be its endpoint coordinate vectors.
Put $\lambda=d+\kappa s$, $\mu=(1+s)/2$. The upper left entry of
$\lambda I-J$ is $\lambda-s=d(1-s)>0$. Eliminating this entry subtracts
$[(1-R)/(4d(1-s))]\mathbf e_1\mathbf e_1^{\mathsf T}$ from the remaining
block. Its coefficient is at most $\mu/2$. Hence the Schur complement is
bounded below by the convex combination
\begin{align*}
 (1-\mu)\bigl(aI-G+\tfrac{\eta}{2}\mathbf e_k\mathbf e_k^{\mathsf T}\bigr)
 +\mu\bigl(I-G-\tfrac{\eta}{2}\mathbf e_k\mathbf e_k^{\mathsf T}
                    -\tfrac12\mathbf e_1\mathbf e_1^{\mathsf T}\bigr).
\end{align*}
The first matrix is positive semidefinite. For even $n$ the top eigenvalue
of $G$ is $\cos(\pi/(k+1))=a$. For odd $n$ the positive vector with
entries $\sin(2j\pi/(2k+1))$, $1\le j\le k$, gives the top eigenvalue
$a$ of $G-\mathbf e_k\mathbf e_k^{\mathsf T}/2$. The endpoint recurrence
uses $\sin(2(k+1)\pi/(2k+1))=-\sin(2k\pi/(2k+1))$.
The quadratic form of the second matrix at $v$ is
\[
 \tfrac12\sum_{j=1}^{k-1}(v_{j+1}-v_j)^2+\tfrac{1-\eta}{2}v_k^2 .
\]
For even $n$ it is positive definite. For odd $n\ge5$ its kernel
consists of the constants, and the positive sine vector is nonconstant.
The convex combination is therefore positive definite for $0<\mu<1$.
This proves the upper bound. Changing $s$ to $-s$ negates $J$ up to
conjugation by alternating signs, giving the lower bound as well.

For $n=3$ we have $a=(\sqrt5-1)/4$. Put $c=\kappa s$,
\[
 G_0=\begin{pmatrix}s-c&\sqrt{1-R}/2\\ \sqrt{1-R}/2&-c\end{pmatrix},
 \qquad \mathbf f=\binom{0}{1/2},
\]
and $K=d^2I-G_0^2-\mathbf f\mathbf f^{\mathsf T}$. We show that $K$ is
positive definite. By the three-term recurrence, $K$ represents the quadratic form $L\mapsto\int hL^2\,d\nu$ on the linear polynomials in the orthonormal basis $\sqrt{1-R},P_1$.
We claim that $T=L^2+\alpha h$ for a linear polynomial $L$ and some
$\alpha\ge0$. To see this, choose $L$ to take the values $-\sqrt{T(c-d)}$ and $\sqrt{T(c+d)}$ at the two endpoints.
Then $T-L^2$ is a multiple of $h$.
If both endpoint values of $T$ are positive, evaluation at the zero of $L$ gives $\alpha\ge0$.
If either value vanishes, $T$ has a double zero there, since $c-d$ and $c+d$ lie inside $(-1,1)$, and $T$ is itself a square.
Now $K_{11}=d^2(1-s^2)-(1-R)/4>0$ since $R\ge s^2$ and $d>1/2$.
Using \eqref{tr:eq:identity} and $4a^2+2a=1$ gives
\[
 \det K=\frac{(1-R)^2\bigl(5-16a+(14a-4)R\bigr)}
                  {64\bigl(2-(1-a)R\bigr)^2}>0,
\]
since $2/7<a<5/16$. Thus $K$ is positive definite. Since $T$ is nonzero,
\[
\int hT\,d\nu=\int hL^2\,d\nu+\alpha\int h^2\,d\nu>0.
\]

We have thus shown that $|p(z)|>b_n$ at every nonreal point of $\Gamma$. At $\pm1$ the endpoint estimates give
$|p(z)|\ge b_n$. Write $M_\Gamma=\min_\Gamma|p|$. For $|w|<M_\Gamma$,
Rouché's theorem shows that $p-w$ has a zero inside $\Gamma$, since
$p(0)=0$. Hence $p(\Delta)$ contains the disk $|w|<M_\Gamma$. For every
polynomial other than $B_n(z)$ and $-B_n(-z)$ the inequalities at both
endpoints are strict, so compactness of $\Gamma$ gives $M_\Gamma>b_n$.
The two extremal polynomials omit their respective endpoints, as proved above.
\end{proof}

A normalized univalent polynomial with real coefficients is typically
real. Indeed, \(p(z)\) and \(p(\bar z)\) are conjugate, so \(\Im p\) does not
vanish at nonreal points of \(\Delta\), and it is positive near the
origin in the upper half-disk since \(p'(0)=1\). Since \(B_n\) and
\(-B_n(-z)\) are univalent (Lemma~\ref{lem:brandt}),
Theorem~\ref{thm:vthree-typically-real} holds for univalent polynomials
with real coefficients as well. Their Koebe radius is
\(\rho_n^{\mathbb R}=b_n\), and the extremal polynomials are \(B_n(z)\) and
\(-B_n(-z)\) only.

\section{The Koebe radius for complex univalent polynomials of degrees one, two, three and four}\label{sec:complex-covering}

Let $\rho_n$ be the Koebe radius for normalized univalent polynomials
of degree at most $n$ with complex coefficients. Since this class contains
the polynomials with real coefficients, $\rho_n\le\rho_n^{\mathbb R}$.
In degree one the only polynomial is $p(z)=z$, and both radii are one.
In degree two $p(z)=z+\alpha z^2$ is univalent precisely when
$|\alpha|\le1/2$, since $p(z)-p(\zeta)=(z-\zeta)(1+\alpha(z+\zeta))$. As in the proof
of Theorem~\ref{thm:vthree-typically-real}, its Koebe radius is
$1-|\alpha|$. Thus both radii are $1/2$, and the extremal polynomials are the
normalized rotations of $z+z^2/2$. Here and below a \emph{normalized
rotation} of $p$ is the polynomial $e^{-i\varphi}p(e^{i\varphi}z)$ with
real $\varphi$. It is again normalized, it is univalent together with
$p$, and its image is the image of $p$ rotated about the origin.

In degree three the radii already differ. For complex univalent cubics the
extremal polynomial was found in \cite[Theorem~1]{Solyanik}, and the squared
radius \(Z=\rho_3^2\) is the unique real root of
\begin{equation}\label{eq:cubic-radius-v3}
 27Z^3-54Z^2+63Z-8=0 .
\end{equation}
This cubic can be solved in radicals. Setting \(Z=2/3+u\) gives
\(u^3+u+2/3=0\). If \(v=\sqrt[3]{2+\sqrt3}\), then
\(v^{-1}=\sqrt[3]{2-\sqrt3}\) and \(v^3-v^{-3}=2\sqrt3\), and the identity
\((v-v^{-1})^3+3(v-v^{-1})=v^3-v^{-3}\) gives \(u=-(v-v^{-1})/\sqrt3\).
Hence
\begin{equation}\label{eq:rho3}
 \rho_3=\sqrt{\frac23-
  \frac{\sqrt[3]{2+\sqrt3}-\sqrt[3]{2-\sqrt3}}{\sqrt3}}=0.37859\ldots,
\end{equation}
which is smaller than the Koebe radius \(b_3=(3-\sqrt5)/2=0.38196\ldots\)
for real univalent polynomials
(Figure~\ref{fig:complex-cubic-v3}). In particular, \(b_3-\rho_3>0.0033\).

For quartics the extremal polynomial has no short closed form: its
coefficients are algebraic numbers of high degree. We describe how it is
determined. By compactness an extremal
quartic exists: a normalized univalent polynomial \(p\) of degree at most
four whose image omits a value \(-w_0\) with \(|w_0|=\rho_4\). This value
lies on the boundary curve \(p(\partial\Delta)\), and after a rotation we
may assume that it is the image of \(-1\), so that \(p(-1)=-w_0\). If the
boundary curve had enough freedom near this point, a small deformation
of \(p\) would move it closer to the origin without destroying
univalence. As Theorem~\ref{thm:quartic} shows, the extremal quartic
is rigid: its boundary curve has a cusp at the point nearest to the
origin, so that \(p'(-1)=0\), and it touches
itself at two points (Figure~\ref{fig:complex-quartic-v3}). We use these
three conditions to parametrize the candidates and then minimize the
distance from the cusp to the origin.

Brandt's quartic \(B_4(z)=z+\tfrac76z^2+\tfrac23z^3+\tfrac16z^4\) also
has a cusp at the boundary point nearest to the origin, since \(B_4'(-1)=0\), but its
boundary touches itself only once, at \(-1/2\)
(Figure~\ref{fig:brandt-four}). Complex coefficients give two more real
degrees of freedom, and the extremal quartic uses them for a second
point of self-tangency. Its coefficients differ from those of \(B_4\)
by less than \(0.23\).

Every normalized quartic with \(p(-1)=-w_0\) and \(p'(-1)=0\) has the form
\begin{equation}\label{eq:quartic-form}
 p(z)=z(1+z)^2-w_0z^2(3+2z)+cz^2(1+z)^2
\end{equation}
with complex parameters \(w_0\) and \(c\). Indeed, the three polynomials
on the right are normalized or vanish to second order at zero, the first
and third vanish to second order at \(-1\), and \(z^2(3+2z)\) equals
\(1\) at \(-1\) with zero derivative there.

The two preimages of each point of self-tangency are the endpoints of
a chord of the unit circle. Write $z_j=(t_j+i)/(t_j-i)$ with $t_j$ real,
and take $(z_1,z_2)$ and $(z_3,z_4)$ as the two chords. For a chord with
endpoints $z,z'$ put $e_1=z+z'$ and $e_2=zz'$. The divided differences
of $z(1+z)^2$, $z^2(3+2z)$ and $z^2(1+z)^2$ at its endpoints are
\[
 \mathcal A=1+2e_1+e_1^2-e_2,\quad
 \mathcal B=3e_1+2e_1^2-2e_2,\quad
 \mathcal C=e_1+2e_1^2-2e_2+e_1^3-2e_1 e_2 .
\]
Let $\mathcal A_j,\mathcal B_j,\mathcal C_j$ be their values at the $j$th
chord. Equality of the values of \eqref{eq:quartic-form} at the ends of
the $j$th chord gives
$\mathcal A_j-w_0\mathcal B_j+c\,\mathcal C_j=0$, and eliminating $c$ yields
\[
 w_0(t)=\frac{\mathcal A_1\mathcal C_2-\mathcal A_2\mathcal C_1}
             {\mathcal B_1\mathcal C_2-\mathcal B_2\mathcal C_1},
 \qquad V(t)=|w_0(t)|^2 .
\]
Thus $V$ is a rational function of $t=(t_1,t_2,t_3,t_4)$ with rational
coefficients. Its value is the squared distance from the origin to the
cusp of the quartic \eqref{eq:quartic-form} whose boundary takes equal
values at the ends of the two chords. The extremal quartic corresponds
to a critical point of $V$.

\begin{lemma}\label{lem:quartic}
The function $V$ has a unique critical point $t_*$ in the box
\[
 Q=[0.52,0.53]\times[-0.68,-0.67]\times[0.34,0.35]\times[-0.26,-0.25],
\]
and the Hessian of $V$ at $t_*$ has two positive and two negative
eigenvalues.
\end{lemma}

The proof of the lemma is computer-assisted; we describe how it is
carried out. Newton's method for $\nabla V(t)=0$, started at
\(t^{(0)}=(1/2,-2/3,1/3,-1/4)\), converges in a few steps to a point of
$Q$. Write $V=N/M$ with integer polynomials $N,M$; interval arithmetic
shows that $M>0$ on $Q$. The box $Q$ is bisected, and on each subbox
the Krawczyk operator (an interval form of Newton's method) for
$\nabla V$ is evaluated. For $75$ subboxes it shows that there is no
critical point, and for the remaining one that the Newton map takes an
inner cube into its interior and is a contraction there. This gives
exactly one critical point $t_*$ in $Q$. At $t_*$ the leading principal
minors of the Hessian have the signs $-,-,-,+$, so that it has two
positive and two negative eigenvalues.

For two chords write $[\mathcal A,\mathcal C]=\mathcal A_1\mathcal C_2
-\mathcal A_2\mathcal C_1$, and likewise for the other pairs.

\begin{theorem}\label{thm:quartic}
The Koebe radius for normalized univalent polynomials of degree at most
four with complex coefficients is
\[
 \rho_4=\sqrt{V(t_*)}=0.33123\ldots .
\]
Up to normalized rotations and the complex conjugation
$p(z)\mapsto\overline{p(\bar z)}$ the extremal polynomial is unique, and it
is
\[
 p(z)=z(1+z)^2-w_0z^2(3+2z)+cz^2(1+z)^2,
\]
where
\[
 w_0=\frac{[\mathcal A,\mathcal C]}{[\mathcal B,\mathcal C]}\Big|_{t=t_*},
 \qquad
 c=\frac{[\mathcal A,\mathcal B]}{[\mathcal B,\mathcal C]}\Big|_{t=t_*},
\]
and $t_*$ is the critical point of Lemma~\ref{lem:quartic}.
\end{theorem}

\begin{proof}
The proof is computer-assisted. It consists of the following steps,
each of which reduces to a finite verification in exact rational or
interval arithmetic.

\emph{A test for univalence.} For $p(z)=z+a_2z^2+a_3z^3+a_4z^4$ put
\begin{equation}\label{eq:quartic-dieudonne}
 D_x(w)=w^3+xa_2w^2+(x^2-1)a_3w+x(x^2-2)a_4 .
\end{equation}
By Dieudonné's criterion \cite{Dieudonne}, $p$ is univalent precisely
when all roots of $D_x$ lie in the closed unit disk for $0\le x\le 2$. Two Schur--Cohn reductions
of $D_x$ produce three real polynomials $\Lambda_1,\Lambda_2,\Lambda_3$
in $y=x^2$, whose
coefficients are polynomials in the real and imaginary parts of
$a_2,a_3,a_4$. Univalence requires $\Lambda_1,\Lambda_2,\Lambda_3\ge0$ on $[0,4]$.
Conversely, $\Lambda_1,\Lambda_2>0$ and $\Lambda_3\ge0$ on $[0,4]$ imply
univalence.

\emph{The extremal polynomial.} The candidate is characterized by a
cusp at $-1$ and two boundary self-tangencies, that is, by zeros of $\Lambda_3$
at two interior parameters $0<x_1<x_2<2$ and at $x=2$, together with the Lagrange
conditions for the minimum of $|p(-1)|^2$. This is a system of eleven
real polynomial equations. A contraction argument in interval
arithmetic shows that it has exactly one solution in a box of radius
$10^{-33}$ around its numerical solution. Bounds for the Bernstein
coefficients of $\Lambda_1$, $\Lambda_2$ and
$\Lambda_3/\bigl((4-y)(y-x_1^2)^2(y-x_2^2)^2\bigr)$
show that this polynomial is univalent, and a similar bound shows that
$-1$ is the only nearest boundary point.

\emph{A necessary condition.} Let $p$ be any extremal quartic, rotated
so that a nearest boundary point is $p(-1)=-w_0$. The boundary Schwarz
lemma applied to $-p^{-1}(-w_0z)/z$ gives $p'(-1)=\gamma w_0$ with
$0\le\gamma\le(1-|w_0|^2)/(2(1-\Re w_0))$; if $p'(-1)=0$, take
$\gamma=0$. Solving the two linear equations $p(-1)=-w_0$ and
$p'(-1)=\gamma w_0$ for $a_2$ and $a_3$ gives
\[
 a_2=2+a_4+(\gamma-3)w_0,\qquad a_3=1+2a_4+(\gamma-2)w_0 .
\]
Thus $p$ is determined by $w_0$, $a_4$ and $\gamma$. Elementary estimates give
$|a_4|\le1/4$, $|a_2|\le1+|a_4|$ and $|a_3|\le5/6$.

\emph{Global search.} Every extremal quartic satisfies $|w_0|\le r_*$, where $r_*$
is the upper bound for $\rho_4$ obtained from the univalent candidate above.
Since conjugation preserves the radius, we may assume that $\Im w_0\ge 0$.
In the five real parameters $\Re w_0$, $\Im w_0$,
$\Re a_4$, $\Im a_4$ and $\gamma$ these conditions define a bounded box.
A subdivision of this box discards every subbox on which, by interval
arithmetic, one of the following necessary inequalities fails: the
Schur--Cohn conditions, the bound for $\gamma$, the coefficient bounds,
and the condition $\Re[\overline{G_x}(3G_x-2\zeta G_x')]\ge0$ for $|\zeta|=1$,
where $G_x(\zeta)=\zeta^3D_x(1/\zeta)$. It holds since $G_x$ has no zeros
in the open disk. We also apply the Schur test to the reciprocal of
$(p(z)+w_0)/(1+z)$, since this quotient has no zeros in the unit disk.
The remaining subboxes lie in a cube of radius $10^{-6}$ about the
extremal polynomial.

\emph{Local minimality.} In this cube $|p(-1)|^2$ is bounded below by
a Lagrange function with positive multipliers, whose Hessian has positive
diagonal entries and is strictly diagonally dominant, hence positive definite. Thus $|p(-1)|^2$ is
strictly larger than at the extremal polynomial unless the two
coincide. Finally the chord endpoints of the extremal polynomial lie in
$Q$, and the stationarity of $|p(-1)|^2$ gives $\nabla V=0$ there, so
that they form the critical point $t_*$ of Lemma~\ref{lem:quartic}.
\end{proof}

The saddle structure of $V$ explains the result. Moving the chord
endpoints keeps the critical point at $-1$ and the equal values at the
ends of each chord. Along the two directions in which $V$ decreases the
boundary curve crosses itself, and the quartic is no longer univalent;
along the two other directions the cusp moves away from the origin.
Thus $V(t_*)$ is the smallest value of $V$ compatible with univalence.

The weaker inequality $\rho_4<b_4=1/3$ is proved independently, without
computer assistance, in Theorem~\ref{thm:all-complex-gap}.

Already in degree four the Koebe radius is algebraically complicated.

\begin{theorem}\label{thm:quartic-galois}
The number $\rho_4^2$ is algebraic of degree $74$, and $\rho_4$ is
algebraic of degree $148$. The Galois group of the minimal polynomial
of $\rho_4^2$ is the symmetric group $S_{74}$. In particular $\rho_4$ is
not expressible by radicals.
\end{theorem}

This theorem is also established by computation, which can be checked
as follows. To obtain the equation for $\rho_4^2$, write $V=N/M$ with
integer polynomials $N,M$ and eliminate $t_1,t_2,t_3,t_4$ and $u$ from
\[
 N-\tau M=0,\qquad \nabla N-\tau\nabla M=0,\qquad uM=1 .
\]
These equations say that $\tau$ is a critical value of $V$. Factor the
resulting polynomial in $\tau$ over $\mathbb Q$ and take the irreducible
factor $F$ that vanishes at $V(t_*)$. Then $F$ has degree $74$, and
$\rho_4^2$ is its only zero in $(1/10,1/9)$. The polynomial $F(X^2)$ is
irreducible modulo $1999$, so $\rho_4$ has degree $148$. Modulo $63499$
the polynomial $F$ splits into distinct irreducible factors of degrees
$1$, $6$ and $67$. The Galois group of $F$ therefore contains a
$67$-cycle and an odd permutation. It is transitive of degree $74$,
since $F$ is irreducible. It is also primitive. A nontrivial block
system would consist of two blocks of size $37$ or of $37$ blocks of
size two. The $67$-cycle permutes the blocks in orbits of length $1$
or $67$. There are at most $37$ blocks, so it fixes every block. It then
permutes the letters inside each block, which has at most $37<67$
letters, so it would be the identity. This contradiction proves
primitivity. By Jordan's
theorem \cite[Theorem~1.1]{QuarticJones} it equals $S_{74}$.

In every degree the number $\rho_n$ is algebraic. Indeed, let $\mathcal O_n$
consist of the positive real numbers omitted in $\Delta$ by at least
one normalized univalent polynomial of degree at most $n$. A normalized
rotation carries any omitted value to its modulus, so $\rho_n=\inf\mathcal O_n$.
In real and imaginary coordinates the conditions that $p$ be injective
in $\Delta$ and omit $r$ there are given by polynomial equalities and
inequalities over $\mathbb Q$ with quantifiers over the reals. Eliminating
the quantifiers shows that $\mathcal O_n$ is semialgebraic over $\mathbb Q$
\cite{Seidenberg}. Such a subset of the line has only algebraic
finite endpoints. Since $\mathcal O_n$ contains $1$ and is bounded below by
zero, its infimum is algebraic.

\section{The difference between the Koebe radii for real and complex univalent polynomials}\label{sec:strict-all}

In this section we prove that \(\rho_n<b_n\) for every \(n\ge4\): the
Koebe radius for complex univalent polynomials is strictly smaller than
the Koebe radius for real univalent polynomials. We also give a lower
bound for the difference \(b_n-\rho_n\). The bound is far from optimal, but in return the proof
is of moderate length and, with some effort, readable.

In degrees one and two the two radii coincide, and in degree three both
are known explicitly, with \(b_3-\rho_3>0.0033\)
(Section~\ref{sec:complex-covering}). For \(n\ge5\) we construct a univalent polynomial with complex
coefficients that omits a value closer to the origin than \(b_n\), as a
small perturbation of Brandt's polynomial. This construction needs room
among the polynomials of degree at most \(n\), which is available only
from \(n=5\) on. In degree four we use instead an explicit polynomial.

To prove \(\rho_n<b_n\) it suffices to find one normalized univalent
polynomial of degree at most \(n\) with an omitted value of modulus less
than \(b_n\). Brandt's polynomial omits \(-b_n\) and is exactly extremal. It is natural to move its boundary point \(-b_n\) slightly
towards the origin while keeping univalence. By
Theorem~\ref{thm:vthree-typically-real}, every univalent polynomial with
real coefficients covers the disk of radius \(b_n\), so the perturbation
must have nonreal coefficients.

The obstruction is geometric. The boundary curve of Brandt's polynomial
touches itself. For \(2\le k<m/2\) the points \(e^{\pm 2\pi ik/m}\) have
the same image on the negative real axis, and near it the upper and the
lower arcs are both tangent to the real axis, the upper from above and
the lower from below (for \(n=4\) this is the point \(-1/2\) in
Figure~\ref{fig:brandt-four}). Because of these contacts \(B_n\) cannot
simply be pushed so that \(B_n(-1)\) moves towards the origin: a generic
perturbation drives the two arcs at a contact through each other, and
univalence is lost. We therefore first open the contacts and only then
move the point \(-b_n\).

The contacts are opened by a term \(i\varepsilon A\), where \(A\) is a
polynomial with real coefficients. Write \(A(e^{it})=X_A(t)+iY_A(t)\). On the upper arc
at the angle \(t\) this term equals \(-\varepsilon Y_A(t)+i\varepsilon
X_A(t)\), and on the lower arc at the angle \(-t\) it equals
\(\varepsilon Y_A(t)+i\varepsilon X_A(t)\). Thus near a contact both
arcs are lifted by the same amount, while they are shifted horizontally
in opposite directions along their common tangent. Since each arc lies
on its own side of the tangent and is close to a parabola there, after
the opposite shifts the points of the two arcs with equal real parts lie
at distance of order \(\varepsilon\) from the contact, where the arcs
are already separated vertically by order \(\varepsilon^2\). In this way
\(i\varepsilon A\) turns each contact into a gap of order
\(\varepsilon^2\).

The polynomial \(A\) must satisfy several conditions. It has degree at
most \(n\) and vanishes to second order at zero, so that the perturbed
polynomial stays normalized. It vanishes at \(-1\), so that the point
\(-b_n\) does not move, and its derivative vanishes there too, so that
the perturbation is small near \(-1\), where the two arcs meet. At every
contact angle \(t_k=2\pi k/m\) the horizontal shift \(Y_A(t_k)\) must be
nonzero, and \(X_A'(t_k)=0\), so that the common lift does not tilt the
arcs against each other. All these conditions hold at all contacts
simultaneously for
\[
 A(z)=mH(z)-zH'(z),\qquad H(z)=z^{(m-\ell)/2}(1+z)^\ell,
\]
where \(\ell=3\) for odd \(m\) and \(\ell=4\) for even \(m\). On the
circle \(A(e^{it})=e^{imt/2}\bigl((m/2)\chi(t)+i\chi'(t)\bigr)\) with
\(\chi(t)=(2\cos(t/2))^\ell\). The degree of \(A\) is \((m+\ell)/2\), and
its lowest power is \(z^{(m-\ell)/2}\). Thus \(A\) has degree at most
\(n\) and vanishes to second order at zero exactly when \(m\ge\ell+4\),
that is, for \(n\ge5\). In degree four every polynomial with real
coefficients of degree at most four that vanishes to second order at
\(0\) and at \(-1\) is a multiple of \(z^2(1+z)^2\), which equals
\(e^{3it}(2\cos(t/2))^2\) at \(z=e^{it}\). At the only contact angle \(2\pi/3\) this is real, so
\(i\varepsilon A\) gives no horizontal shift there. This is why degree
four is treated separately.

The term \(i\varepsilon A\) leaves the point \(-b_n\) in place. It is
moved by the second term \(\delta\varepsilon^2S\) with
\(S(z)=z^2(3+2z)\). This polynomial has real coefficients, vanishes to second order at
zero, and satisfies \(S(-1)=1\) and \(S'(-1)=0\), so the perturbed
polynomial takes the value \(-b_n+\delta\varepsilon^2\) at \(-1\). Its
size \(\delta\varepsilon^2\) is smaller than the gaps of order
\(\varepsilon^2\) opened by \(i\varepsilon A\), so the arcs do not close
again. This is why the two perturbations have different orders,
\(\varepsilon\) and \(\delta\varepsilon^2\).

It remains to check that the whole boundary curve of the perturbed
polynomial is a Jordan curve. Near the contacts this follows from the
gaps just described. Away from them the boundary curve of \(B_n\) is
separated from itself, and a small perturbation creates no
self-intersections, provided we know quantitatively how \(B_n\) behaves
there: how fast its argument grows on the arc through \(1\), how fast
its real part grows on the two arcs ending at \(-1\), and how these two
parts of the curve are separated. These properties go back to Brandt
\cite[Lemma~8, (393)--(414)]{Brandt}. We give a proof, since we need
them in a quantitative form. The explicit values of \(\varepsilon\) and
\(\delta\) chosen below make every step a short estimate, and they give
the bound \(2^{-212}(n+2)^{-26}\).

\begin{lemma}\label{lem:brandt}
Let $n\ge3$, $\theta=\pi/m$ and $X(t)+iY(t)=B_n(e^{it})$. Then
\begin{equation}\label{eq:brandt-XY}
\begin{aligned}
 X(t)&=\frac{1}{2(\cos t-a)}+\frac{(1-a)\cot(t/2)\sin(mt)}{2m(\cos t-a)^2},\\
 Y(t)&=\frac{(1-a)\cot(t/2)\sin^2(mt/2)}{m(\cos t-a)^2},
\end{aligned}
\end{equation}
and the following hold.
\begin{enumerate}
\item[(i)] The argument of $B_n(e^{it})$ increases strictly on
$[0,4\theta]$.
\item[(ii)] $X$ increases strictly on $[3\theta,\pi]$. If $m\ge7$, then
$X'(t)\ge\sin t/64$ there.
\item[(iii)] $X(t)<0$ for $3\theta\le t\le\pi$. Moreover
$Y(t)/|X(t)|<11/50$ for $4\theta\le t\le\pi$, while
$Y(3\theta)/|X(3\theta)|>6/25$.
\item[(iv)] $B_n$ maps the upper semicircle onto a Jordan arc in the
closed upper half-plane, and $B_n$ is univalent in $\Delta$.
\end{enumerate}
\end{lemma}

\begin{proof}
The formulas \eqref{eq:brandt-XY} are the real and imaginary parts of
\eqref{eq:brandt-boundary}.

(i) Put $\Phi(\cos t)=\Re\bigl(e^{it}B_n'(e^{it})\overline{B_n(e^{it})}\bigr)$.
This is a polynomial of degree at most $n-1$ in $\cos t$.
By \eqref{eq:brandt-XY}, $Y(t)>0$ on $(0,\pi)$ except at the contact
angles $t_k=2\pi k/m$, $2\le k<m/2$, where
$X(t_k)=1/[2(\cos t_k-a)]<0$. Since $B_n(1)>0$ and $B_n(-1)=-b_n$,
the argument is defined on the upper semicircle and its derivative is
$\Phi/|B_n|^2$. Each $t_k$ is a root of $\Phi(\cos t)$, since
$Y(t_k)=Y'(t_k)=0$. As
$Y\ge0$, the argument takes values in $[0,\pi]$ on the upper semicircle,
and it equals $\pi$ at every $t_k$ and at $\pi$. Rolle's theorem gives
another root between successive contact angles and between the last one
and $\pi$. For even $m$, $\pi$ itself is a root, since $B_n'(-1)=0$ by
the formula for $Y$. These are $n-1$ distinct roots in the variable
$\cos t$, all with $t\ge4\theta$. Also
$\Phi(1)=B_n(1)B_n'(1)>0$, since $B_n(1)\ge b_n$ and
$B_n'(1)=Y'(0)=m/[2(1-a)]$. Hence $\Phi(\cos t)>0$ for $0\le t<4\theta$.

(ii) Differentiation of $X$ gives
\[
 \frac{2(\cos t-a)^2}{\sin t}X'(t)=1+\frac{\sin^2\theta}{\sin^2(t/2)}
 \Bigl[\cos mt-\frac{\sin mt}{m\sin t}\Bigr]
 +\frac{4\sin^2\theta}{m}\cot\frac t2\,\frac{\sin mt}{\cos t-a}.
\]
On $[3\theta,4\theta]$ we have $\sin mt\le0$ and $\cos t<a$. The bracket
is then at least $-1$, the last term is nonnegative, and
$\sin(3\theta/2)\ge\frac{11}8\sin\theta$ for $\theta\le\pi/5$. The right
side is therefore at least $1-64/121>2/5$. On $[4\theta,\pi)$ use
$|\sin mt|\le m\sin t$, $\cot(t/2)\le2/t\le m/(2\pi)$ and
$a-\cos t\ge a-\cos4\theta=2\sin3\theta\sin\theta$. The right side is at
least
\[
 1-\frac{2\sin^2\theta}{\sin^22\theta}
  -\frac{\sin\theta}{\pi\sin3\theta}
 =1-\frac1{1+a}-\frac1{\pi(1+2a)} .
\]
This is positive for $a\ge\cos(2\pi/5)$, and at least $1/5$ for
$a\ge\cos(2\pi/7)$. Since $(\cos t-a)^2\le4$, the bound
$X'(t)\ge\sin t/64$ follows for $m\ge7$.

(iii) For $4\theta\le t<\pi$ the same estimates give
\[
 0\le(a-\cos t)Y(t)\le\frac{1}{2\pi(1+2a)},\qquad
 (a-\cos t)X(t)\le-\frac12+\frac1{4\pi(1+2a)} ,
\]
hence $X<0$ and
$Y/|X|\le2/(2\pi(1+2a)-1)\le2/(2\pi(1+2\cos(2\pi/5))-1)<11/50$. At
$t=\pi$ we have $Y=0$ and $X=-b_n$. At $t=3\theta$ the factor
$\sin(mt)$ vanishes and $\sin^2(mt/2)=1$, so $X(3\theta)<0$ and
\[
 \frac{Y(3\theta)}{|X(3\theta)|}
 =\frac{2\theta}{\pi}\,
  \frac{\sin^2\theta\cos(3\theta/2)}
       {\sin(\theta/2)\sin(3\theta/2)\sin(5\theta/2)} .
\]
With $u=\theta/2=\pi/(2m)$, the multiple-angle formulas for
$\sin(3u)$ and $\sin(5u)$ give
\[
 \frac{Y(3\theta)}{|X(3\theta)|}
 =\frac4\pi\,\frac{u}{\sin u}\,
   \frac{4\cos^2u}{4\cos^2u-1}\,
   \frac{1}{\sec(3u)+4\cos u}
 >\frac8{9\pi}>\frac6{25}.
\]
Indeed, $u/\sin u\ge1$ and $4\cos^2u/(4\cos^2u-1)\ge4/3$.
For every $m\ge5$ we have $u\le\pi/10$, so $\cos(3u)>1/2$ and the
last denominator is less than $6$. On
$[3\theta,4\theta]$ we have $X<0$ by (ii).

(iv) By (i) the arc $\{B_n(e^{it}):0\le t\le3\theta\}$ is a Jordan arc, and
by (ii) so is $\{B_n(e^{it}):3\theta\le t\le\pi\}$. For $t<3\theta$ the
argument is smaller than at $3\theta$. For $3\theta<t\le4\theta$ it is
larger by (i), and for $4\theta\le t\le\pi$ it is larger by (iii), since
all these points lie in the closed second quadrant. Thus the two arcs
meet only at $B_n(e^{3i\theta})$, and their union $\mathcal C$ is a Jordan
arc in the closed upper half-plane. Since $B_n$ is typically real and
increasing on $(-1,1)$, it suffices to prove univalence in the upper
half-disk. Its boundary is mapped onto $\mathcal C$ and the segment
$[-b_n,B_n(1)]$. The arc $\mathcal C$ meets the real axis only at its
endpoints and at the contact values
$B_n(e^{it_k})=1/[2(\cos t_k-a)]<-b_n$. Hence the image of the boundary
is a Jordan curve, and the argument principle gives univalence.
\end{proof}

\begin{theorem}\label{thm:all-complex-gap}
For every $n\ge4$,
\begin{equation}\label{eq:all-gap}
 \rho_n\le b_n-\frac{2^{-212}}{(n+2)^{26}} .
\end{equation}
In particular, the Koebe radius for complex univalent polynomials of
degree at most $n$ is strictly smaller than the Koebe radius for real
univalent polynomials of degree at most $n$.
\end{theorem}

\begin{proof}
For $n=4$, consider the polynomial
\[
 109p_4(z)=109z+(127-19i)z^2+(71-26i)z^3+(17-10i)z^4 .
\]
Write $p_4(z)=z+c_2z^2+c_3z^3+c_4z^4$. By Dieudonné's criterion
\cite{Dieudonne}, it suffices to show that for $0\le x<2$ all roots of
the polynomial \eqref{eq:quartic-dieudonne} with $a_j$ replaced by
$c_j$,
\[
 D_x(w)=w^3+xc_2w^2+(x^2-1)c_3w+x(x^2-2)c_4 ,
\]
lie in the open unit disk. Put \(D_x^\#(w)=w^3\overline{D_x(1/\bar w)}\).
At $x=0$ the roots of $D_0$ lie in the open unit disk, since
$|c_3|<1$. A root on its boundary would be a common root of $D_x$ and
$D_x^\#$. A direct computation shows that their resultant in $w$ is a
nonzero constant multiple of $(4-x^2)\Psi_4(x^2)$, where $\Psi_4$ is a
polynomial of degree $8$ with integer coefficients. The Sturm sequence
of $\Psi_4$ has five sign changes at $0$ and five at $4$. By Sturm's theorem
$\Psi_4$ has no zeros on $[0,4]$. Hence all roots of $D_x$
stay in the open unit disk for $0\le x<2$, and $p_4$ is univalent.

The boundary value $p_4(-1)=(-36-3i)/109$ is omitted, since otherwise
continuity of the inverse would give $-1\in\Delta$. Consequently
\[
 \rho_4^2\le|p_4(-1)|^2=\frac{1305}{11881}
 <\left(\frac13-0.001\right)^2=(b_4-0.001)^2 .
\]
Hence $b_4-\rho_4>0.001$.
It remains to consider $n\ge5$, that is, $m=n+2\ge7$.

Write $X(t)+iY(t)=B_n(e^{it})$. By Lemma~\ref{lem:brandt}, the upper
semicircle maps to a Jordan arc in the closed upper half-plane, and
\[
  Y(t)=g(t)\sin^2(mt/2),\qquad
  g(t)=\frac{1-a}{m(\cos t-a)^2}\cot(t/2),\qquad 0<t<\pi .
\]
The interior contacts with the lower arc occur at the angles
$t_k=2\pi k/m$, $2\le k<m/2$. Put $\ell=3$ if $m$ is odd and $\ell=4$ if
$m$ is even. The two perturbations use the polynomials with real coefficients
\[
 H(z)=z^{(m-\ell)/2}(1+z)^\ell,\qquad A(z)=mH(z)-zH'(z),\qquad
 S(z)=z^2(3+2z).
\]
They have degree at most $n$ and vanish to second order at zero.
We have $A(-1)=A'(-1)=S'(-1)=0$ and $S(-1)=1$.
If $\chi(t)=(2\cos(t/2))^\ell$ and $X_A(t)+iY_A(t)=A(e^{it})$, then
\[
 A(e^{it})=e^{imt/2}\bigl((m/2)\chi(t)+i\chi'(t)\bigr).
\]
In particular $X_A'(t_k)=0$ and $Y_A(t_k)=(-1)^k\chi'(t_k)$.
Also $|Y_A(t_k)|\ge m^{-3}$. For $t_k\le\pi/2$ use
$\sin(t_k/2)\ge 1/m$ and $\cos(t_k/2)\ge 1/\sqrt2$ in $\chi'$.
For $t_k\ge\pi/2$ use $\sin(t_k/2)\ge1/\sqrt2$ and
$\cos(t_k/2)\ge1/m$.

Take $\varepsilon=2^{-100}m^{-6}$, $\delta=2^{-12}m^{-14}$ and
\begin{equation}\label{eq:perturbation}
 P(z)=B_n(z)+i\varepsilon A(z)+\delta\varepsilon^2S(z),
\end{equation}
that is, a small perturbation of Brandt's polynomial $B_n(z)$.
We prove that the image of the unit circle under $P$ is a Jordan curve.

The boundary curve of $B_n$ is a Jordan curve except that its upper and
lower arcs touch at the contact points. A small perturbation can create
self-intersections only where two boundary points are close. We
therefore split the circle into the arc through $1$, where we follow the
argument of $P$, and the two arcs ending at $-1$, where we follow its
real part. Near the contacts the term $i\varepsilon A$ separates the two
arcs, and $\delta\varepsilon^2S$ is too small to close the gap.

We shall need crude bounds for the polynomials involved; they are far
from sharp, but sufficient. Derivatives of boundary parametrizations are
taken in the angle. The uniform bounds are
\[
 \|B_n\|\le m^2,\quad \|\partial_t B_n\|\le m^3,\quad
 \|\partial_t^j A\|\le16m^{j+1}\quad(0\le j\le2).
\]
The first two follow from $|[z^j]B_n|\le j$, which is immediate from
the representation \eqref{tr:eq:rep} since $|U_{j-1}|\le j$.
For $A$, the sum of the coefficients of $H$ is $2^\ell$ and
$[z^j]A=(m-j)[z^j]H$. In particular $\|P-B_n\|\le21\varepsilon m$.

\smallskip\noindent\emph{The arc through $1$.}
We first keep track of the argument on $|t|\le \beta=7\pi/(2m)$.
Let $\Phi$ be the polynomial from the proof of Lemma~\ref{lem:brandt}(i),
so that the derivative of the argument is $\Phi/|B_n|^2$. Its $n-1$
roots are listed there. Also
$\Phi(1)=B_n(1)B_n'(1)\ge m^3/160$, since $B_n(1)\ge b_n\ge1/4$ and
$B_n'(1)=m/[2(1-a)]$.

Put $\psi=\beta/2=7\theta/4$. Each root angle $v$
contributes a factor $1-\sin^2(t/2)/\sin^2(v/2)$ to $\Phi(\cos t)/\Phi(1)$.
Pair each contact angle $2j\theta$ with the root supplied by Rolle's
theorem in the interval that follows it.
For $|t|\le\beta$ both factors are at least
$1-\sin^2\psi/\sin^2(j\theta)$. For even $m$ one root remains at $\pi$.
Since $\sin((m-j)\theta)=\sin(j\theta)$, the sine product formula gives
\[
 \frac{\Phi(\cos t)}{\Phi(1)}
 \ge \prod_{j=2}^{m-2}\left(1-\frac{\sin^2\psi}{\sin^2(j\theta)}\right)
 =\left(\frac{\sin(m\psi)}
 {m\sin\psi\,\bigl(1-\sin^2\psi/\sin^2\theta\bigr)}\right)^2
 >\frac1{648}.
\]
Here $|\sin(m\psi)|=1/\sqrt2$, $m\sin\psi<6$ and $\sin\psi/\sin\theta\le7/4$.
Thus $\Phi(\cos t)>2^{-50}m^3$, and the argument increases at a rate
of at least $2^{-50}/m$ on $[-\beta,\beta]$.

Replacing $B_n$ by $P$ changes $\Phi$ by at most $2^{10}\varepsilon m^4$.
By Lemma~\ref{lem:brandt}(iv), $B_n$ is univalent, so its boundary
values are omitted in $\Delta$. Theorem~\ref{thm:vthree-typically-real}
then gives $|B_n|\ge b_n$ on the circle. Hence the change in its argument
can be chosen everywhere at most $2^8\varepsilon m$.
The perturbed argument still increases strictly on $[-\beta,\beta]$ and spans
less than $2\pi$: the old endpoint arguments are in $(-\pi,\pi)$
and the signs of their imaginary parts persist throughout the
perturbation, since $Y(\beta)\ge m^{-4}$. This proves injectivity there.
If one angle has modulus at most $3\pi/m$ and the other lies in
$[\beta,4\pi/m]$ in modulus, their unperturbed arguments are separated
on the circle by at least $2^{-51}/m^2$. For angles of the same sign,
integrate the preceding derivative from $3\pi/m$ to $\beta$ and use
Lemma~\ref{lem:brandt}(i). For opposite signs use this
bound and $\pi-\arg B_n(e^{3\pi i/m})>\arctan(6/25)$, which follows from
Lemma~\ref{lem:brandt}(iii).
For the remaining angles of modulus at least $4\pi/m$,
Lemma~\ref{lem:brandt}(iii) separates the two sectors by at least
\[
 \arctan\frac{6}{25}-\arctan\frac{11}{50}>\frac1{100}.
\]
Both separations persist for $P$.

\smallskip\noindent\emph{The two arcs ending at $-1$.}
It remains to consider parameters $3\pi/m\le t,v\le\pi$ on the upper
or lower semicircle. By Lemma~\ref{lem:brandt}(ii),
$X'(t)\ge \sin t/64$ there.
On each perturbed arc the real coordinate remains strictly increasing
in $t=|\arg z|$. Up to $\pi/2$ the error in the derivative is at most
$32\varepsilon m^2$ and $\sin t\ge1/m$. From $\pi/2$ onwards the
error is at most $32\varepsilon m^3(\pi-t)$, since $A'(-1)=S'(-1)=0$.
This excludes self-intersections on either arc separately.

To compare opposite arcs, place intervals of radius $\pi/(4m)$ about
each contact angle and about $\pi$, intersecting them with $[3\pi/m,\pi]$.
Off these intervals $Y\ge 1/(32m^4)$: use
$1-a\ge8/m^2$, $\cot(t/2)\ge\pi/(8m)$ and
$\sin^2(mt/2)\ge\sin^2(\pi/8)$. As $Y\ge0$ everywhere, equal perturbed
heights require both parameters to lie in the intervals.
If their real coordinates are equal, then
\[
 42\varepsilon m\ge |X(t)-X(v)|
 \ge\frac{1-\cos(t-v)}{64}\ge\frac{|t-v|^2}{32\pi^2}.
\]
Thus $|t-v|<\pi/(4m)$, which rules out distinct intervals.

Near a contact the two arcs are tangent to the real axis from opposite
sides. The term $i\varepsilon A$ shifts them horizontally in opposite
directions. If the two points have the same real part, at least one of
their parameters differs from $t_k$ by a quantity of order $\varepsilon$. This gives a vertical separation of order $\varepsilon^2$.
In a contact interval write the two parameters as $t_k+u,t_k+v$.
Here $Y(t_k+u)\ge u^2/(16m^2)$ by the formula for $g$.
At the central parameters the two real coordinates differ by
$2\varepsilon |Y_A(t_k)|$. Each perturbed speed is at most $2m^3$,
so equality of the real coordinates forces
$u^2+v^2\ge\varepsilon^2/(2m^{12})$.
As $X_A'(t_k)=0$ and $\|X_A''\|\le16m^3$, the upper height minus the
lower height is at least
\[
 \left(\frac1{16m^2}-8\varepsilon m^3\right)(u^2+v^2)
      -10\delta\varepsilon^2
 \ge \varepsilon^2\left(\frac1{64m^{14}}-10\delta\right)>0 .
\]

Finally, put $\tau=\pi-t$ in the endpoint interval. For even $m$,
$Y(t)\ge\tau^3/(16m)$; for odd $m$, $Y(t)\ge\tau/(2m^3)$.
These follow directly from the sine factor and
$g(t)\ge\tau/m^3$. Writing $k_0=(m-\ell)/2$ gives
$A=z^{k_0}(1+z)^{\ell-1}((m-k_0)(1+z)-\ell z)$, hence $|A|\le6\tau^{\ell-1}$.
Also $|\Im S|=|-3\sin(2\tau)+2\sin(3\tau)|\le13\tau^3$.
The upper height stays positive and the lower height negative up to
the common endpoint. This proves that $P$ is injective on the circle.

The argument principle now gives univalence in the disk: the winding
number of the Jordan boundary is zero outside and one inside, with
positive orientation because $P$ is holomorphic and nonconstant.
The boundary value $P(-1)=-b_n+\delta\varepsilon^2$ is omitted in
the disk. Therefore $\rho_n\le b_n-\delta\varepsilon^2$, which is
\eqref{eq:all-gap}.
\end{proof}

By Theorem~\ref{thm:vthree-typically-real}, every univalent polynomial
with real coefficients covers the disk of radius $b_n$. Since
$\rho_n<b_n$ for $n\ge3$ (Section~\ref{sec:complex-covering} for $n=3$
and Theorem~\ref{thm:all-complex-gap} for $n\ge4$), every complex univalent polynomial of degree at most $n$ that
is extremal for $\rho_n$ has nonreal coefficients.

\section*{Acknowledgments}

The author is grateful to Dmitriy Dmitrishin and Alex Stokolos for useful
discussions of the results of this paper.

In preparing this paper, the author freely used results published in the
open literature, with references, as well as computational software and
various large language models, for writing the text, for computations and
for simplifying proofs. The author bears full responsibility for the
correctness of all results.


\begin{thebibliography}{99}
\bibitem{Bieberbach}
L. Bieberbach, \href{https://archive.org/details/sitzungsberichte1916deut/page/946/mode/2up}{Über die Koeffizienten derjenigen Potenzreihen, welche eine schlichte Abbildung des Einheitskreises vermitteln}, \emph{Sitzungsber. Königl. Preuss. Akad. Wiss. Berlin} (1916), 940--955.
\bibitem{Brandt}
M. Brandt, \href{https://katalog.slub-dresden.de/id/0-1084844761}{\emph{Variationsmethoden für in der Einheitskreisscheibe schlichte Polynome}}, Seminarberichte \textbf{96}, Humboldt-Universität zu Berlin, 1987.
\bibitem{Dieudonne}
J. Dieudonné, Recherches sur quelques problèmes relatifs aux polynômes et aux fonctions bornées d'une variable complexe, \emph{Ann. Sci. École Norm. Sup.} (3) \textbf{48} (1931), 247--358.
\bibitem{DDSS}
J. Dillies, D. Dmitrishin, A. Smorodin and A. Stokolos, \href{https://doi.org/10.15673/tmgc.v14i3.2057}{On the Koebe quarter theorem for polynomials}, \emph{Proc. Int. Geom. Center} \textbf{14} (2021), no.~3, 219--230.
\bibitem{DDSreal}
D. Dmitrishin, K. Dyakonov and A. Stokolos, \href{https://doi.org/10.1007/s13324-019-00305-x}{Univalent polynomials and Koebe's one-quarter theorem}, \emph{Anal. Math. Phys.} \textbf{9} (2019), 991--1004.
\bibitem{DSScover}
D. Dmitrishin, A. Smorodin and A. Stokolos, \href{https://doi.org/10.1016/j.crma.2019.06.010}{On a family of extremal polynomials}, \emph{C. R. Math. Acad. Sci. Paris} \textbf{357} (2019), 591--596.
\bibitem{QuarticJones}
G. A. Jones, \href{https://doi.org/10.1017/S000497271300049X}{Primitive
permutation groups containing a cycle}, \emph{Bull. Aust. Math. Soc.}
\textbf{89} (2014), 159--165.
\bibitem{Koebe07}
P. Koebe, \href{https://geodesic.mathdoc.fr/item/NGWGMP_1907__1907_58678/}{Über die Uniformisierung beliebiger analytischer Kurven}, \emph{Nachr. Königl. Ges. Wiss. Göttingen, Math.-Phys. Kl.} (1907), 191--210.
\bibitem{Koebe09}
P. Koebe, \href{https://gdz.sub.uni-goettingen.de/download/pdf/PPN235181684_0067/PPN235181684_0067.pdf\#page=229}{Über die Uniformisierung der algebraischen Kurven, I}, \emph{Math. Ann.} \textbf{67} (1909), 145--224.
\bibitem{RS1978}
Q.~I. Rahman and J. Szynal, \href{https://doi.org/10.4153/CJM-1978-030-2}{On some classes of univalent polynomials}, \emph{Canad. J. Math.} \textbf{30} (1978), 332--349.
\bibitem{Seidenberg}
A. Seidenberg, \href{https://doi.org/10.2307/1969640}{A new decision method for elementary algebra}, \emph{Ann. of Math.} (2) \textbf{60} (1954), 365--374.
\bibitem{SolyanikCovering}
A. Solyanik, \href{https://arxiv.org/abs/1410.6772}{Note on the covering theorem for complex polynomials}, arXiv:1410.6772 (2014).
\bibitem{Solyanik}
A. Solyanik, \href{https://arxiv.org/abs/2611.22764}{The Koebe radius for univalent cubics}, arXiv:2611.22764 (2026).
\end{thebibliography}
\end{document}